\documentclass[11pt,a4paper]{article}
\usepackage[T1]{fontenc}
\usepackage{lmodern}
\usepackage[margin=28mm,top=27mm,bottom=29mm,headheight=14pt,headsep=8mm]{geometry}
\usepackage{amsmath,amssymb,amsthm}
\usepackage{microtype,booktabs,tikz}
\usepackage{xcolor}
\definecolor{linkink}{HTML}{204864}
\definecolor{leafink}{HTML}{116A69}
\usepackage[colorlinks=true,linkcolor=linkink,citecolor=linkink,urlcolor=linkink,
 pdfauthor={Zijian Deng, Zhen Liu, Chuanshu Wu},
 pdftitle={Sharp linear bound on underlying treewidth for graphs excluding a minor}]{hyperref}
\makeatletter
\def\@listi{\leftmargin\leftmargini
            \parsep 0\p@
            \topsep 4\p@
            \itemsep 2\p@}
\let\@listI\@listi
\@listi
\makeatother
\allowdisplaybreaks[1]
\newtheorem{theorem}{Theorem}[section]
\newtheorem{lemma}[theorem]{Lemma}
\newtheorem{corollary}[theorem]{Corollary}
\newtheorem{proposition}[theorem]{Proposition}
\theoremstyle{definition}
\newtheorem{observation}[theorem]{Observation}
\newtheorem{question}[theorem]{Question}
\DeclareMathOperator{\tw}{tw}
\DeclareMathOperator{\td}{td}
\DeclareMathOperator{\utw}{utw}
\DeclareMathOperator{\Tor}{Tor}
\newcommand{\G}{\mathcal G}
\newcommand{\join}{\oplus}
\newcommand{\minor}{\preccurlyeq}
\newcommand{\noMinor}{\not\preccurlyeq}
\newcommand{\W}{\mathcal W}
\newcommand{\N}{\mathbb N}
\newcommand{\Nzero}{\mathbb N_0}
\newcommand{\doi}[2]{\href{https://doi.org/#1}{#2}}
\newcommand{\arxiv}[1]{\href{https://arxiv.org/abs/#1}{arXiv:#1}}

\title{\vspace{-1.3em}\bfseries\LARGE Sharp linear bound on underlying treewidth\\[3pt] for graphs excluding a minor}

\author{Zijian Deng\thanks{School of Mathematics and Statistics, Lingnan Normal University, Zhanjiang, Guangdong 524048, China. [\texttt{zj1329205716@163.com}]}
\and Zhen Liu\thanks{Center for Discrete Mathematics, Fuzhou University, Fuzhou, Fujian 350108, China. [\texttt{1552580575@qq.com}]}
\and Chuanshu Wu\thanks{Center for Discrete Mathematics, Fuzhou University, Fuzhou, Fujian 350108, China. [\texttt{cswu97@126.com}]}}
\date{}
\begin{document}
\maketitle
\vspace{-2.3em}
\begin{abstract}
We prove that for every connected graph $X$ of treedepth $h \ge 2$, every $X$-minor-free graph $G$ is a subgraph of $H \boxtimes K_{O_X(\mathrm{tw}(G)+1)}$ for some graph $H$ of treewidth at most $2h-3$, and that this bound $2h-3$ is best possible for every $h \ge 2$.
As an immediate consequence, $\mathrm{utw}(\mathcal G_X) \le 2\mathrm{td}(X)-1$ for every nonempty graph $X$, answering a question of Dujmovi\'c et al.\ on the polynomial dependence of underlying treewidth on the treedepth of an excluded minor.
\end{abstract}
\begin{center}
\begin{minipage}{.92\textwidth}
\end{minipage}
\end{center}

\section{Introduction}\label{sec:intro}
How small can the treewidth of a quotient of a graph be when each part has bounded size? The quotient of a vertex partition has one vertex per part and an edge between two parts whenever an edge of the graph joins them. Write \(\N=\{1,2,\ldots\}\) and \(\Nzero=\{0,1,2,\ldots\}\). For \(b\in\N\), the strong product \(H\boxtimes K_b\) replaces each vertex of \(H\) by a clique of order \(b\) and joins two such cliques completely whenever their vertices in \(H\) are adjacent. Writing \(G\subseteq F\) when \(G\) is isomorphic to a subgraph of \(F\), a nonempty graph \(G\) satisfies \(G\subseteq H\boxtimes K_b\) precisely when \(G\) has a partition into parts of size at most \(b\) whose quotient embeds in \(H\).

Campbell et al.~\cite{Campbell} introduced the \emph{underlying treewidth} \(\utw(\G)\) of a graph class \(\G\) as the least \(u\in\Nzero\) for which there exists a function \(f\colon\Nzero\to\N\) such that every nonempty \(G\in\G\) admits a graph \(H\) satisfying
$G\subseteq H\boxtimes K_{f(\tw(G))}$ and $\tw(H)\le u,$
where \(\tw\) denotes treewidth and \(f\) is called a \emph{treewidth binding function}.

For a graph \(X\), write \(\G_X\) for the class of all graphs having no \(X\)-minor; members of \(\G_X\) need not be connected. Campbell et al.~\cite{Campbell} proved that \(\utw(\G_{K_s})=s-2\) for \(s\ge2\) and \(\utw(\G_{K_{s,t}})=s\) for \(s\ge1\) and \(t\ge\max\{s,3\}\). Illingworth, Scott and Wood~\cite{ISW} established these bounds with linear binding functions.

The \emph{closure} of a rooted forest joins two distinct vertices precisely when one is an ancestor of the other, and its \emph{vertex-height} is the maximum number of vertices on a root-to-leaf path. The \emph{treedepth} \(\td(X)\) of a nonempty graph \(X\) is the minimum vertex-height of a rooted forest on \(V(X)\) whose closure contains \(E(X)\). For \(h,d\in\N\), write \(C_{h,d}\) for the closure of the complete \(d\)-ary rooted tree of vertex-height \(h\), in which each internal vertex has \(d\) children and every root-to-leaf path has \(h\) vertices; in particular, \(C_{1,d}=K_1\) and \(C_{2,d}=K_{1,d}\). Because every clique in a forest closure lies on a single root-to-leaf path and \(C_{h,d}\) contains \(K_h\), we have \(\td(C_{h,d})=h\).

For a nonempty graph \(X\) of treedepth \(h=\td(X)\), Dujmovi\'c et al.~\cite[Theorem~2 and Lemma~10]{Grid} proved that
\[
   h-2\le \utw(\G_X)\le 2^{h+1}-4
\]
with a linear binding function for the upper bound, and asked the following question.

\begin{question}[\cite{Grid}]\label{q:grid}
Can the upper bound on $\utw(\G_X)$ be improved? In particular, is $\utw(\G_X)$ at most a polynomial function of $\td(X)$?
\end{question}

Our main theorem gives the exact maximum value of \(\utw(\G_X)\) over connected graphs \(X\) of given treedepth, achieved with a linear binding function.

\begin{theorem}\label{thm:main}
Let \(X\) be a connected graph of order \(n\) and treedepth \(h\ge2\), and put \(c_X=2^{(h-1)^2+1}(n-h+6)\). For every \(t\in\N\) and every \(X\)-minor-free graph \(G\) with \(\tw(G)<t\), there exists a graph \(H\) satisfying
\[
   G\subseteq H\boxtimes K_{c_Xt}\qquad\text{and}\qquad \tw(H)\le 2h-3.
\]
In particular, for every integer \(h\ge2\),
\begin{equation}\label{eq:sharp}
 \max_{\substack{X\ \mathrm{connected}\\ \td(X)=h}}\utw(\G_X)
             =\utw(\G_{C_{h,3}})=2h-3 .
\end{equation}
\end{theorem}

Setting \(t=\tw(G)+1\) yields the linear binding function \(f(w)=c_X(w+1)\) for \(w\in\Nzero\), while the lower bound in~\eqref{eq:sharp} holds against arbitrary binding functions. For instance, \(K_h\) and \(C_{h,3}\) both have treedepth \(h\), whereas \(\utw(\G_{K_h})=h-2\) and \(\utw(\G_{C_{h,3}})=2h-3\). The only connected graph of treedepth \(1\) is \(K_1\), whose exclusion leaves only the empty graph.

Theorem~\ref{thm:main} also resolves Question~\ref{q:grid} for arbitrary (possibly disconnected) graphs. Indeed, for any nonempty graph \(X\) of order \(n\) and treedepth \(h\ge1\), adding a universal vertex produces a connected graph \(X^+=K_1\join X\) of order \(n+1\) and treedepth at most \(h+1\) (in fact equal to \(h+1\), with \(h+1\ge2\)) containing \(X\), so Theorem~\ref{thm:main} gives \(\utw(\G_X)\le\utw(\G_{X^+})\le 2h-1\) with a linear binding function. Connectedness in Theorem~\ref{thm:main} cannot be dropped from the bound \(2h-3\): for \(h\ge2\), the disconnected graph \(2C_{h,3}\) has treedepth \(h\), yet the graph \(G_1(h,n)\) constructed in Section~\ref{sec:lower} excludes \(2C_{h,3}\) as a minor (deleting its apex destroys at most one copy of \(C_{h,3}\), and \(C_{h,3}\noMinor T_{h,n}\) by Lemma~\ref{lem:lower}), so Lemma~\ref{lem:iter} forces \(\utw(\G_{2C_{h,3}})\ge 2h-2\).

To prove Theorem~\ref{thm:main}, we work with a family of joins that remains closed under our inductive reduction. Write \(A\join B\) for the join of two disjoint graphs, obtained from their disjoint union by adding all edges between \(V(A)\) and \(V(B)\), and write \(dF\) for the disjoint union of \(d\) copies of \(F\). For \(k,d\in\N\), define
\[
   J(k,0,d)=K_k,\qquad
   J(k,r,d)=K_k\join (dC_{r,d})\quad (r\in\N),
\]
and call the displayed \(K_k\) the \emph{designated clique} of \(J(k,r,d)\). Taking one vertex of the designated \(K_k\) as the root of \(C_{r+1,d}\) yields the identity
\begin{equation}\label{eq:join}
          J(k,r,d)=K_{k-1}\join C_{r+1,d}\qquad (r\in\Nzero),
\end{equation}
where \(K_0\) denotes the empty graph. Every \(J(k,r,d)\) is therefore connected and has treedepth \(k+r\): placing the \(k\) designated vertices on a chain above the \(d\) copies of \(C_{r,d}\) gives a witnessing tree of vertex-height \(k+r\), while \(J(k,r,d)\) contains \(K_{k+r}\).

For \(k,r,d\in\N\), define
\begin{equation}\label{eq:c}
    c_{k,r}(d)=2^{(k+r-1)^2-k(k-1)+1}(d+k+4).
\end{equation}

\begin{theorem}\label{thm:joins}
Let \(k,r,d,t\in\N\). Every \(J(k,r,d)\)-minor-free graph \(G\) with \(\tw(G)<t\) satisfies
\[
   G\subseteq H\boxtimes K_{c_{k,r}(d)t}\qquad\text{for some graph }H\text{ with }\tw(H)\le k+2r-2.
\]
Moreover, for every \(d\ge3\), we have \(\utw(\G_{J(k,r,d)})=k+2r-2\).
\end{theorem}

\begin{proof}[Proof of Theorem~\ref{thm:main} assuming Theorem~\ref{thm:joins}]
Fix a rooted forest on \(V(X)\) of vertex-height \(h\) witnessing \(\td(X)=h\). Since no edge in the closure joins distinct trees of the forest and \(X\) is connected, this forest is a single rooted tree \(T\). Fix a root-to-leaf path \(P\) of \(h\) vertices in \(T\). Every vertex of \(T\) has at most one child on \(P\) and at most \(n-h\) children in \(V(T)\setminus V(P)\), hence at most \(d=n-h+1\ge1\) children in total. Mapping the root of \(T\) to the root of the underlying complete \(d\)-ary tree of \(C_{h,d}\) and mapping the children of each vertex injectively into the children of its image preserves all ancestor relations, so
\[
   X\subseteq C_{h,d}=J(1,h-1,d).
\]
Restricting any model of \(J(1,h-1,d)\) to \(V(X)\) yields a model of \(X\), whence \(\G_X\subseteq\G_{J(1,h-1,d)}\). Applying Theorem~\ref{thm:joins} with \(k=1\) and \(r=h-1\ge1\) gives a host \(H\) of treewidth at most \(1+2(h-1)-2=2h-3\) with factor \(c_{1,h-1}(d)t=c_Xt\) by~\eqref{eq:c}. Finally, since \(C_{h,3}=J(1,h-1,3)\) is connected of treedepth \(h\), the equality in Theorem~\ref{thm:joins} for \(d=3\) yields~\eqref{eq:sharp}.
\end{proof}

Related product structure theorems for excluded trees bound the pathwidth of the host in terms of the radius of the tree~\cite{CJR,Tree}, and Hodor, La, Micek and Rambaud~\cite{Topo} established an underlying treewidth bound for excluded topological minors. For ordinary minors, our proof uses edge contractions both to root the designated clique at prescribed terminals and to absorb adjacent external components into bounded-size boundary parts during the partition induction.

\section{Preliminaries}\label{sec:pre}
All graphs are finite, simple and undirected. We write \([k]=\{1,\ldots,k\}\) for \(k\in\N\), and \([0]=\varnothing\). For \(S\subseteq V(G)\), write \(G[S]\) for the subgraph induced by \(S\), \(G-S=G[V(G)\setminus S]\), and \(N_G(S)\) for the set of vertices in \(V(G)\setminus S\) having a neighbor in \(S\); we also identify a subgraph with its vertex set when taking neighborhoods or deleting vertices. Two vertex sets are \emph{adjacent} if some edge of \(G\) has one endpoint in each. Write \(G^{+S}\) for the graph obtained from \(G\) by adding all missing edges with both endpoints in \(S\).

A \emph{model} of a graph \(F\) in \(G\) is a family \((B_v:v\in V(F))\) of pairwise disjoint nonempty subsets of \(V(G)\), called \emph{branch sets}, such that \(G[B_v]\) is connected for every \(v\in V(F)\) and \(B_u,B_v\) are adjacent in \(G\) whenever \(uv\in E(F)\). We write \(F\minor G\) if \(G\) contains a model of \(F\), and \(F\noMinor G\) otherwise. If \((B_v:v\in V(F))\) is a model of \(F\) in \(G\) and \((P_u:u\in V(G))\) is a model of \(G\) in \(G^*\), then \(\bigl(\bigcup_{u\in B_v}P_u:v\in V(F)\bigr)\) is a model of \(F\) in \(G^*\).

A \emph{separation} of \(G\) is a pair \((A,B)\) of subsets of \(V(G)\) such that \(A\cup B=V(G)\) and no edge of \(G\) joins \(A\setminus B\) to \(B\setminus A\); its \emph{order} is \(|A\cap B|\). By Menger's theorem, for any \(U,V\subseteq V(G)\) and \(p\in\N\), either \(G\) contains \(p\) pairwise vertex-disjoint paths from \(U\) to \(V\) (allowing trivial one-vertex paths in \(U\cap V\)), or \(G\) admits a separation \((A,B)\) of order less than \(p\) with \(U\subseteq A\) and \(V\subseteq B\).

A \emph{tree decomposition} of a graph \(H\) consists of a nonempty tree \(T\) and a family of bags \((W_x:x\in V(T))\) with \(W_x\subseteq V(H)\) such that every vertex \(v\in V(H)\) has a nonempty connected occurrence subtree \(T[\{x\in V(T):v\in W_x\}]\), and every edge of \(H\) has both endpoints in some bag. Its \emph{width} is \(\max_{x\in V(T)}|W_x|-1\), and the \emph{treewidth} \(\tw(H)\) is the minimum width over all tree decompositions of \(H\); in particular, \(\tw(\varnothing)=-1\). By the Helly property for subtrees of a tree, every clique of \(H\) is contained in some bag. Treewidth is minor-monotone (contracting an edge unites two intersecting occurrence subtrees and deletes vertices outside the model), and adding one universal vertex increases treewidth by at most \(1\) (by adding that vertex to every bag).

For a nonempty graph \(H\), an \emph{\(H\)-partition} of a graph \(G\) is a map \(\pi\colon V(G)\to V(H)\) such that every edge \(uv\in E(G)\) satisfies \(\pi(u)=\pi(v)\) or \(\pi(u)\pi(v)\in E(H)\). Its \emph{parts} are the preimages \(\pi^{-1}(x)\) for \(x\in V(H)\), which may be empty, and its \emph{width} is \(\max_{x\in V(H)}|\pi^{-1}(x)|\). A nonempty set \(S\subseteq V(G)\) is an \emph{exact part} of \(\pi\) if \(\pi^{-1}(x)=S\) for some \(x\in V(H)\). We write \(\pi(S)=\{\pi(v):v\in S\}\). For every graph \(G\), nonempty graph \(H\), and \(b\in\N\),
\begin{equation}\label{eq:partition}
 G\subseteq H\boxtimes K_b
 \quad\Longleftrightarrow\quad
 G\text{ admits an }H\text{-partition of width at most }b.
\end{equation}

The following gluing lemma permits non-injective identification along a clique, which is needed when distinct boundary parts of a subproblem attach to vertices in the same part of an already constructed partition.

\begin{lemma}\label{lem:glue}
Let \(H_0\) and \(H_1\) be disjoint nonempty graphs, let \(K\subseteq V(H_1)\) be a (possibly empty) clique in \(H_1\), and let \(\varphi\colon K\to V(H_0)\) be a map whose image \(\varphi(K)\) is a clique in \(H_0\). Let \(H\) be obtained from \(H_0\cup H_1\) by identifying each \(x\in K\) with \(\varphi(x)\) and suppressing loops and parallel edges. Then \(\tw(H)\le\max\{\tw(H_0),\tw(H_1)\}\).
\end{lemma}
\begin{proof}
Let \((T_0,(W_t^0))\) and \((T_1,(W_t^1))\) be optimal tree decompositions of \(H_0\) and \(H_1\). Choose nodes \(t_0\in V(T_0)\) and \(t_1\in V(T_1)\) with \(\varphi(K)\subseteq W_{t_0}^0\) and \(K\subseteq W_{t_1}^1\) (choosing arbitrary nodes if \(K=\varnothing\)), and form a tree \(T\) from \(T_0\cup T_1\) by adding the edge \(t_0t_1\). Keep the bags \(W_t^0\) on \(T_0\), and replace each bag \(W_t^1\) on \(T_1\) by \(\widetilde W_t^1=(W_t^1\setminus K)\cup\varphi(W_t^1\cap K)\), so \(|\widetilde W_t^1|\le |W_t^1|\).

No two vertices of \(H_0\) are identified in \(H\). For each \(y\in\varphi(K)\), the occurrence subtrees in \(T_1\) of all \(x\in K\) with \(\varphi(x)=y\) contain \(t_1\), so their union is a connected subtree of \(T_1\) meeting the occurrence subtree of \(y\) in \(T_0\) across the edge \(t_0t_1\). All other vertices have unchanged occurrence subtrees in \(T_0\) or \(T_1\), and every edge of \(H\) comes from an edge covered in \(T_0\) or \(T_1\). Thus \(T\) witnesses \(\tw(H)\le\max\{\tw(H_0),\tw(H_1)\}\).
\end{proof}

\section{Rooting the clique in a join}\label{sec:root}
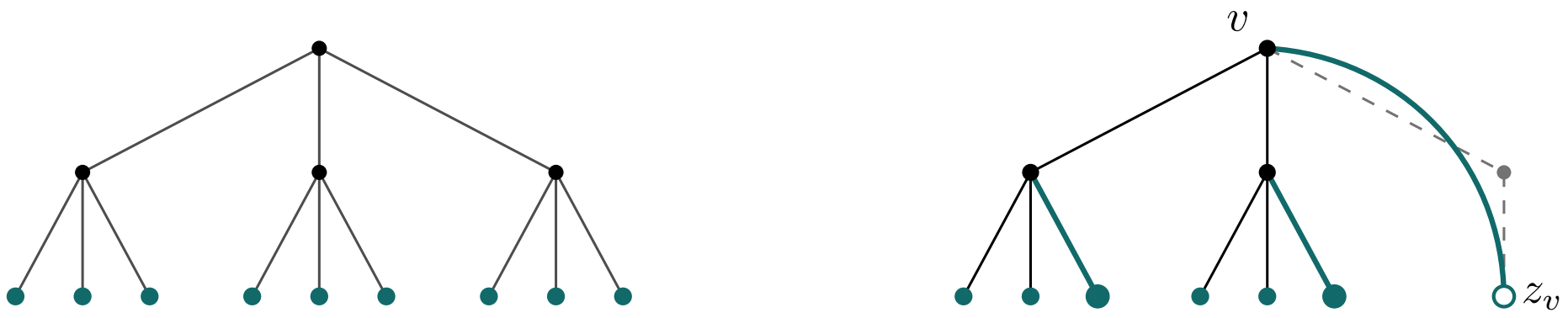
\begin{figure}[!htbp]
\centering
\begin{tikzpicture}[x=.62cm,y=.78cm,line width=.57pt]
\begin{scope}
\foreach \x in {-3,0,3}{
 \draw[black!70] (0,2.5)--(\x,1.25);
 \foreach \s in {-.85,0,.85}{
   \draw[black!70] (\x,1.25)--(\x+\s,0);
   \fill[leafink] (\x+\s,0) circle (2pt);
 }
 \fill (\x,1.25) circle (1.7pt);
}
\fill (0,2.5) circle (1.7pt);
\node[below,font=\small] at (0,-.25) {(a) Common leaf color};
\end{scope}
\begin{scope}[xshift=7.45cm]
\foreach \x in {-3,0}{
 \draw (0,2.5)--(\x,1.25);
 \foreach \s in {-.85,0}{
   \draw (\x,1.25)--(\x+\s,0);
   \fill[leafink] (\x+\s,0) circle (2pt);
 }
 \draw[very thick,leafink] (\x,1.25)--(\x+.85,0);
 \draw[fill=white,leafink,thick] (\x+.85,0) circle (2.3pt);
 \fill (\x,1.25) circle (1.9pt);
}
\draw[dashed,black!55] (0,2.5)--(3,1.25)--(3,0);
\fill[black!55] (3,1.25) circle (1.6pt);
\draw[very thick,leafink] (0,2.5) to[bend left=43] (3,0);
\fill (0,2.5) circle (1.9pt);
\draw[leafink,thick,fill=white] (3,0) circle (2.3pt);
\node[above left,font=\small] at (0,2.5) {\(v\)};
\node[right,font=\small] at (3,0) {\(z_v\)};
\node[below,font=\small] at (0,-.25) {(b) A leaf in each branch set};
\end{scope}
\end{tikzpicture}
\caption{Leaf selection in Lemma~\ref{lem:leaf} for \(b=3\), \(d=2\) and \(m=3\). In (b), thick edges join each internal vertex of \(T_d\) to its chosen leaf \(z_v\) in the closure of \(T_b\); other closure edges are omitted.}
\label{fig:leaf}
\end{figure}

We begin with a quantitative leaf-selection lemma; the first assertion is the complete-tree case of~\cite[Lemma~7]{Topo}, while the second uses closure edges to place a monochromatic leaf into every branch set, as illustrated in Figure~\ref{fig:leaf}.

\begin{lemma}\label{lem:leaf}
Let \(m,b,q\in\N\) and \(D\ge qb\). For every coloring of the leaves of a complete \(D\)-ary rooted tree of vertex-height \(m\) with at most \(q\) colors, there exists a complete \(b\)-ary subtree with the same root and vertex-height \(m\) whose leaves all receive the same color. Moreover, if \(1\le d<b\), then the closure of this \(b\)-ary subtree contains a model of \(C_{m,d}\) in which every branch set contains one of these monochromatic leaves.
\end{lemma}
\begin{proof}
Proceeding bottom-up from the leaves, assign to each internal vertex a most frequent color among its \(D\) children; by pigeonhole, at least \(\lceil D/q\rceil\ge b\) of its children have that color. Starting at the root and retaining \(b\) children of the root's assigned color at every retained internal vertex produces the desired monochromatic \(b\)-ary subtree \(T_b\).

Now assume \(1\le d<b\). If \(m=1\), the root itself is the unique leaf and forms a model of \(C_{1,d}=K_1\). If \(m\ge2\), retain \(d\) children in \(T_b\) at each retained internal vertex to form a complete \(d\)-ary subtree \(T_d\) with the same root and vertex-height \(m\). Each internal vertex \(v\) of \(T_d\) has at least \(b-d\ge1\) unused children in \(T_b\setminus V(T_d)\); fix one such child \(u_v\) and pick a leaf \(z_v\) of \(T_b\) in the subtree \(T_b(u_v)\) of \(T_b\) rooted at \(u_v\) (possibly \(z_v=u_v\)). Because \(V(T_d)\) contains the root and is closed under taking parents while \(u_v\notin V(T_d)\), the subtrees \(T_b(u_v)\) avoid \(V(T_d)\) and are pairwise disjoint across distinct internal vertices \(v\) of \(T_d\). Assigning branch set \(\{v,z_v\}\) to each internal vertex \(v\) of \(T_d\) and \(\{w\}\) to each leaf \(w\) of \(T_d\) gives pairwise disjoint branch sets, each connected via the closure edge \(vz_v\), realizing all ancestor adjacencies of \(C_{m,d}\) and containing a leaf of \(T_b\).
\end{proof}

In a model of \(J(a,m,d)\), call the branch sets indexed by the designated \(K_a\) the \emph{clique branch sets}. For \(R\subseteq V(G)\), we say that the model is \emph{rooted at \(R\)} if every vertex of \(R\) lies in a clique branch set and no two vertices of \(R\) lie in the same clique branch set. Unlike the neighbor-attachment condition used in~\cite{Grid}, including the terminals directly inside the clique branch sets allows us to retain \(R\) inside the torso below.

For \(k,d\in\N\), set
\begin{equation}\label{eq:b}
                         b_k(d)=2^k(d+3k+1).
\end{equation}
We first record how models and separations restrict across a separation separating \(R\) from a universal branch set.

\begin{lemma}\label{lem:restrict}
Let \((B_x:x\in V(F))\) be a model of a graph \(F\) in \(G^{+R}\). Suppose \((A,B)\) is a separation of \(G\) with \(R\subseteq A\) and \(B_z\subseteq B\setminus A\) for some universal vertex \(z\) of \(F\), and put \(S=A\cap B\).
\begin{enumerate}
\item The sets \((B_x\cap B:x\in V(F))\) form a model of \(F\) in \(G[B]^{+S}\).
\item If \((A',B')\) is a separation of \(G[B]\) with \(S\subseteq A'\) and \(B_y\cap B\subseteq B'\setminus A'\) for some \(y\in V(F)\), then \((A\cup A',B')\) is a separation of \(G\) of the same order as \((A',B')\) satisfying \(B_y\subseteq B'\setminus(A\cup A')\).
\end{enumerate}
\end{lemma}
\begin{proof}
Since \(R\subseteq A\), adding edges inside \(R\) creates no edge meeting \(B\setminus A\), so \((A,B)\) is also a separation of \(G^{+R}\), and every added edge of \(G^{+R}\) with both endpoints in \(B\) has both endpoints in \(R\cap B\subseteq S\). Because \(z\) is universal in \(F\) and \(B_z\subseteq B\setminus A\), every branch set \(B_x\) (\(x\ne z\)) has a neighbor of \(B_z\) in \(G^{+R}\), which cannot lie in \(A\setminus B\) and hence belongs to \(B_x\cap B\); thus every \(B_x\cap B\) is nonempty. Along any path in \(G^{+R}[B_x]\) between two vertices of \(B_x\cap B\), each maximal excursion into \(A\setminus B\) enters and exits through \(S\) and may therefore be shortcut by an edge of \(S\) in \(G[B]^{+S}\), so \((G[B]^{+S})[B_x\cap B]\) is connected. Finally, if \(xy\in E(F)\) and no edge of \(G^{+R}\) between \(B_x\) and \(B_y\) has both endpoints in \(B\), then an edge between them has at least one endpoint in \(A\setminus B\); each of \(B_x,B_y\) either contains the other endpoint in \(S\) or meets both \(A\setminus B\) and \(B\), hence meets \(S\) by connectivity in \(G^{+R}\). Completing \(S\) therefore restores the adjacency between \(B_x\cap B\) and \(B_y\cap B\), proving~(i).

For~(ii), \(S=A\cap B\subseteq A'\) and \(B'\subseteq B\) imply \((A\cup A')\cap B'=A'\cap B'\) and ensure that no edge of \(G\) joins \((A\cup A')\setminus B'\) to \(B'\setminus(A\cup A')=B'\setminus A'\subseteq B\setminus A\). By~(i), \(B_y\cap B\) is nonempty, and by hypothesis it is disjoint from \(S\subseteq A'\). Since \(G^{+R}[B_y]\) is connected and \((A,B)\) is a separation of \(G^{+R}\), we have \(B_y\subseteq B\setminus A\), whence \(B_y=B_y\cap B\subseteq B'\setminus(A\cup A')\).
\end{proof}

\begin{lemma}\label{lem:root}
Let \(R\subseteq V(G)\) have size \(k\ge1\), and let \(a,m,d,D\in\N\) satisfy \(a\ge k+1\) and \(D\ge b_k(d)\). For every model \((B_x)\) of \(J(a,m,D)\) in \(G^{+R}\), at least one of the following holds:
\begin{enumerate}
\item \(G\) contains a model of \(J(a,m,d)\) rooted at \(R\);
\item \(G\) admits a separation \((A,B)\) of order less than \(k\) with \(R\subseteq A\) and \(B_z\subseteq B\setminus A\) for some vertex \(z\) of the designated \(K_a\).
\end{enumerate}
\end{lemma}
\begin{proof}
We adapt the contraction strategy of~\cite[Lemma~12]{Grid} to terminal inclusion, inducting on \(|V(G)|\) with \(k,a,m,d,D\) fixed. Assume that~(ii) fails.

\smallskip\noindent\emph{Case 1: Some branch set \(B_{x_0}\) satisfies \(|B_{x_0}|\ge2\) and \(B_{x_0}\not\subseteq R\).}
Pick \(u\in B_{x_0}\setminus R\) and a neighbor \(v\in B_{x_0}\) of \(u\) in \(G^{+R}[B_{x_0}]\). Since \(u\notin R\), we have \(uv\in E(G)\). Contract \(uv\) in \(G\) to form \(G'\), keeping the label \(v\) for the contracted vertex whenever \(v\in R\). No two vertices of \(R\) are identified, so the image \(R'\) of \(R\) still has size \(k\), and \((G^{+R})/uv=(G')^{+R'}\). Thus \((B_x)\) induces a model \((B'_x)\) of \(J(a,m,D)\) in \((G')^{+R'}\).

Apply the induction hypothesis to \(G'\) with terminals \(R'\). If~(i) holds in \(G'\), expanding the contracted vertex into \(\{u,v\}\) inside whichever branch set contains it (if any) yields a model of \(J(a,m,d)\) in \(G\) rooted at \(R\). Otherwise~(ii) holds in \(G'\): expanding the contracted vertex back to \(\{u,v\}\) on each side containing it gives a separation \((A,B)\) of \(G\) with \(R\subseteq A\) and \(B_z\subseteq B\setminus A\) for some \(z\) in the designated \(K_a\) (as \(uv\) lay inside a single branch set \(B_{x_0}\)). Because the separation order increases by at most \(1\) upon expansion and~(ii) fails in \(G\), the set \(S=A\cap B\) must have size \(k\) and contain both \(u\) and \(v\).

In \(G[A]\) there exist \(k\) vertex-disjoint paths from \(R\) to \(S\): otherwise Menger's theorem gives a separation \((A_1,A_2)\) of \(G[A]\) of order less than \(k\) with \(R\subseteq A_1\) and \(S\subseteq A_2\), and then \((A_1,A_2\cup B)\) is a separation of \(G\) with intersection \(A_1\cap(A_2\cup B)=A_1\cap A_2\) of size less than \(k\) and \(B_z\subseteq B\setminus A\subseteq (A_2\cup B)\setminus A_1\), contradicting the failure of~(ii). Moreover, \(u\in S\setminus R\) and \(|S|=|R|=k\) imply \(R\setminus S\ne\varnothing\), so \(A\setminus B\ne\varnothing\) and \(|B|<|V(G)|\).

Since every vertex \(z\) of the designated \(K_a\) is universal in \(J(a,m,D)\), Lemma~\ref{lem:restrict}(i) restricts \((B_x)\) to a model of \(J(a,m,D)\) in \(G[B]^{+S}\). Applying induction to \(G[B]\) with terminals \(S\) cannot yield~(ii), as Lemma~\ref{lem:restrict}(ii) would lift that separation to \(G\) and contradict our assumption. Hence \(G[B]\) contains a model of \(J(a,m,d)\) rooted at \(S\). Because \(|S|=k\), every vertex of \(S\) is an endpoint of one of the \(k\) disjoint \(R\)--\(S\) paths in \(G[A]\), so these paths meet \(B\) only at \(S\), and terminals in \(R\cap S\) lie on trivial paths. Also \(R\cap B\subseteq S\), so no non-terminal branch set in \(G[B]\) meets \(R\). Unioning each of the \(k\) terminal clique branch sets with the path ending at its vertex of \(S\) produces a model of \(J(a,m,d)\) in \(G\) rooted at \(R\).

\smallskip\noindent\emph{Case 2: Every branch set \(B_x\) is either a singleton or contained in \(R\).}
At most \(k\) branch sets meet \(R\). Discarding every copy of \(C_{m,D}\) that has a branch set meeting \(R\) leaves at least \(D-k\) copies whose branch sets are all singletons outside \(R\); we identify those branch sets with their vertices, so all edges of these copies lie in \(G-R\).

Order the \(a\) clique branch sets permanently. Each leaf of a remaining copy of \(C_{m,D}\) lies outside \(R\), so its adjacencies in \(G^{+R}\) to the \(a\) clique branch sets use genuine edges of \(G\); choose one neighbor in \(G\) in each of the \(a\) clique branch sets and color the leaf by the resulting \(a\)-tuple. Every nonsingleton clique branch set is contained in \(R\); if the nonsingleton clique branch sets have sizes \(s_1,\ldots,s_j\), then \(\sum_{i=1}^j s_i\le |R|=k\), so the number of available colors is at most
\[
                   \prod_{i=1}^j s_i\le 2^{\sum_{i=1}^j s_i}\le 2^k.
\]
Put \(p=d+2k+1\). By~\eqref{eq:b}, \(D-k=2^k p+k(2^k-1)\ge 2^k p\), and in particular \(D\ge 2^k p\). Applying Lemma~\ref{lem:leaf} (with \(b=p\) and \(q=2^k\)) in each remaining copy selects a complete \(p\)-ary subtree of vertex-height \(m\) with monochromatic leaves. By pigeonhole among at least \(2^k p\) copies, at least \(p\) of these subtrees share the same leaf color. Fix \(p\) such subtrees, and let \(Q\) be the set of the \(a\) coordinates of their common tuple. Since the \(a\) clique branch sets are pairwise disjoint, \(|Q|=a\), every selected leaf is adjacent in \(G\) to every vertex of \(Q\), and \(Q\) is disjoint from the \(p\) selected trees. Furthermore, each vertex of \(Q\setminus R\) came from a clique branch set not contained in \(R\), hence a singleton clique branch set, so \(Q\setminus R\) is a clique in \(G\).

Let \(T\) be the union of \(Q\) and the vertex sets of the \(p\) selected trees. Notice that \(R\cap T=R\cap Q\). In \(G\), there exist \(k\) vertex-disjoint paths from \(R\) to \(T\): otherwise Menger's theorem gives a separation \((A,B)\) of \(G\) of order less than \(k\) with \(R\subseteq A\) and \(T\subseteq B\); since \(Q\subseteq T\subseteq B\) and \(|Q|=a\ge k+1>|A\cap B|\), some vertex \(q\in Q\) lies in \(B\setminus A\), which avoids \(R\subseteq A\) and therefore forms an entire singleton clique branch set \(\{q\}\subseteq B\setminus A\), yielding~(ii).

Truncate each of the \(k\) paths at its first vertex in \(T\). Terminals in \(R\cap Q\) yield trivial one-vertex paths. Assign each path ending in \(Q\) to its endpoint, and assign the remaining paths (which end in \(T\setminus Q\)) injectively to unused vertices of \(Q\), which is possible as \(|Q|=a>k\). Extend each path ending at a vertex \(w\in T\setminus Q\) to its assigned representative \(q\in Q\) as follows: if \(w\) is a leaf of its selected tree, append the edge \(wq\in E(G)\); if \(w\) is an internal vertex (so \(m\ge2\)), choose a descendant leaf \(\ell\) of \(w\) in that tree avoiding all \(k\) truncated path endpoints and all at most \(k-1\) leaves chosen for earlier extensions---possible because \(w\) has at least \(p=d+2k+1>2k-1\) descendant leaves---and append the closure edge \(w\ell\in E(G)\) followed by \(\ell q\in E(G)\). Since the truncated paths meet \(T\) only at their endpoints and the assigned targets for extended paths were unused in \(Q\), the \(k\) resulting paths in \(G\) are pairwise vertex-disjoint and meet at most \(k\) of the \(p\) selected trees.

Initialize the clique branch set \(C_q\) of each \(q\in Q\) as the vertex set of the path assigned to \(q\), or \(\{q\}\) if no path was assigned; in every case \(q\in C_q\), each \(G[C_q]\) is connected, and each terminal of \(R\) lies in a distinct \(C_q\). For each \(q\in Q\cap R\) (of which there are at most \(k\)), pick a leaf \(\ell^*_q\) from a distinct untouched selected tree and replace \(C_q=\{q\}\) by \(\{q,\ell^*_q\}\). Because \(\ell^*_q\) is adjacent in \(G\) to all of \(Q\) (including \(q\) itself) and \(Q\setminus R\) is already a clique in \(G\), every \(G[C_q]\) is connected and all \(\binom{a}{2}\) pairs of sets \(C_q\) are adjacent in \(G\). At least \(p-2k=d+1>d\) selected trees remain completely untouched. Applying the second assertion of Lemma~\ref{lem:leaf} (as \(1\le d<p\)) in \(d\) of these untouched trees produces \(d\) disjoint models of \(C_{m,d}\) in \(G\) in which every branch set contains a selected leaf adjacent in \(G\) to all of \(Q\), completing a model of \(J(a,m,d)\) in \(G\) rooted at \(R\).
\end{proof}

For \(C\subseteq V(G)\), the \emph{torso} \(\Tor_G(C)\) is the graph obtained from \(G[C]\) by completing \(N_G(W)\) into a clique for every component \(W\) of \(G-C\). Although \(\Tor_G(C)\) need not be a minor of \(G\) in general, we call a model \((P_v:v\in C)\) of \(\Tor_G(C)\) in \(G\) \emph{faithful} if \(P_v\cap C=\{v\}\) for every \(v\in C\).

\begin{lemma}\label{lem:core}
Let \(R\subseteq V(G)\) have size \(k\ge1\), and let \(m,d,D\in\N\) satisfy \(D\ge b_k(d)\). If \(G\) contains no model of \(J(k+1,m,d)\) rooted at \(R\), then there exists a set \(C\subseteq V(G)\) with \(R\subseteq C\) such that:
\begin{enumerate}
\item every component \(W\) of \(G-C\) satisfies \(|N_G(W)|<k\);
\item \(\Tor_G(C)\) admits a faithful model in \(G\); and
\item \(J(k+1,m,D)\noMinor\Tor_G(C)\).
\end{enumerate}
\end{lemma}
\begin{proof}
Following the reduction scheme of~\cite[Lemma~14]{Grid}, we induct on \(|V(G)|\). If \(J(k+1,m,D)\noMinor G\), then \(C=V(G)\) satisfies~(i)--(iii) trivially with singleton branch sets. Otherwise fix a model \((B_x)\) of \(J(k+1,m,D)\) in \(G\) (hence in \(G^{+R}\)) and apply Lemma~\ref{lem:root} with \(a=k+1\). Outcome~(i) is excluded by hypothesis, so separations as in~(ii) exist. Over all separations of \(G\) and vertices \(z\) of the designated \(K_{k+1}\) satisfying~(ii) for this fixed model \((B_x)\), choose \((A,B)\) of minimum order \(s=|S|<k\), where \(S=A\cap B\). Put \(W=B\setminus A\); since \(B_z\subseteq W\), we have \(W\ne\varnothing\) and \(|A|<|V(G)|\).

We claim that \(G[B]\) contains pairwise disjoint connected subsets \((K_v:v\in S)\) forming a clique model with \(K_v\cap S=\{v\}\) for each \(v\in S\). When \(s=0\) the empty family suffices. When \(1\le s<k\), Lemma~\ref{lem:restrict}(i) yields a restricted model of \(J(k+1,m,D)\) in \(G[B]^{+S}\), and we apply Lemma~\ref{lem:root} in \(G[B]\) with terminals \(S\), keeping \(a=k+1\ge s+1\) and noting \(D\ge b_k(d)>b_s(d)\). Outcome~(ii) in \(G[B]\) would lift via Lemma~\ref{lem:restrict}(ii) to a separation of \(G\) of order less than \(s\) for \((B_x)\), contradicting the minimality of \(s\). Thus \(G[B]\) has a model of \(J(k+1,m,d)\) rooted at \(S\), and its \(s\) clique branch sets \((K_v:v\in S)\) containing the vertices of \(S\) satisfy the claim.

Put \(G'=G[A]^{+S}\), and define \(P_v=K_v\) for \(v\in S\) and \(P_v=\{v\}\) for \(v\in A\setminus S\). Because \(K_v\subseteq B\) and \(K_v\cap S=\{v\}\), we have \(P_v\cap A=\{v\}\) for every \(v\in A\), and \((P_v:v\in A)\) is a model of \(G'\) in \(G\). Any model of \(J(k+1,m,d)\) in \(G'\) rooted at \(R\subseteq A\) would compose with \((P_v:v\in A)\) to produce a model of \(J(k+1,m,d)\) in \(G\) rooted at \(R\), which is impossible. By the induction hypothesis applied to \(G'\) (since \(|A|<|V(G)|\)), there exists \(C\) with \(R\subseteq C\subseteq A\) satisfying~(i)--(iii) in \(G'\).

Let \(Z\) be any component of \(G-C\). We check that \(N_G(Z)\) has size less than \(k\) and forms a clique in \(\Tor_{G'}(C)\):
\begin{itemize}
\item If \(Z\cap W=\varnothing\), then \(Z\subseteq A\setminus C\) lies in a component \(Y\) of \(G'-C\), so \(N_G(Z)\subseteq N_{G'}(Y)\).
\item If \(Z\cap W\ne\varnothing\) and \(S\subseteq C\), then \((A,B)\) separates \(W\) from \(A\setminus C\) in \(G-C\), forcing \(Z\subseteq W\) and \(N_G(Z)\subseteq S\), which is a clique of size \(s<k\) in \(G'[C]\subseteq\Tor_{G'}(C)\).
\item If \(Z\cap W\ne\varnothing\) and \(S\setminus C\ne\varnothing\), then the nonempty clique \(S\setminus C\) of \(G'-C\) lies in a single component \(Y\) of \(G'-C\). Every step of \(Z\) from \(W\) into \(A\setminus C\) enters through \(S\setminus C\subseteq V(Y)\), so \(Z\subseteq W\cup V(Y)\). Moreover, every vertex of \(S\cap C\) is adjacent in \(G'\) to \(S\setminus C\subseteq V(Y)\), whence
\[
           N_G(Z)\subseteq (S\cap C)\cup N_{G'}(Y)=N_{G'}(Y).
\]
\end{itemize}
In all three cases \(|N_G(Z)|<k\) and \(N_G(Z)\) is a clique in \(\Tor_{G'}(C)\). Since \(G[C]\subseteq G'[C]\), it follows that \(\Tor_G(C)\) is a spanning subgraph of \(\Tor_{G'}(C)\), giving~(i) and~(iii). Composing the faithful model \((Q_c:c\in C)\) of \(\Tor_{G'}(C)\) in \(G'\) with \((P_v:v\in A)\) yields a model \((M_c:c\in C)\) of \(\Tor_G(C)\) in \(G\) satisfying \(M_c\cap C=(M_c\cap A)\cap C=Q_c\cap C=\{c\}\) for all \(c\in C\), proving~(ii).
\end{proof}

Crucially, if \((M_c:c\in C)\) is a faithful model of \(\Tor_G(C)\) in \(G\) and \(R\subseteq C\), then \(M_c\cap R\subseteq M_c\cap C=\{c\}\) is empty for every \(c\in C\setminus R\); deleting the branch sets indexed by \(R\) therefore gives
\begin{equation}\label{eq:faithful}
                     \Tor_G(C)-R\minor G-R .
\end{equation}

\section{Packing rooted models}\label{sec:packing}
Throughout this section, fix \(k\in\N\) and pairwise disjoint nonempty sets \(R_1,\ldots,R_k\subseteq V(G)\) with \(|R_j|\le2\) for each \(j\in[k]\). Put \(P=\bigcup_{j=1}^k R_j\), and let \(R=\{r_1,\ldots,r_k\}\) be a set of \(k\) new vertices disjoint from \(V(G)\). For each \(Z\subseteq V(G)\setminus P\), define the auxiliary graph \(A(Z)\) on \(Z\cup R\) by taking \(G[Z]\), making \(R\) a clique, and adding an edge \(r_jz\) whenever \(z\in Z\) has a neighbor in \(R_j\) in \(G\). Because \(G[R_j]\) need not be connected, \(A(Z)\) need not be a minor of \(G\).

Fix \(r,d\in\N\) and set \(B=2^k(d+1)\). A nonempty connected vertex set \(Z\subseteq V(G)\setminus P\) of \(G-P\) is called a \emph{witness} if \(A(Z)\) contains a model rooted at \(R\) of
\begin{equation}\label{eq:witness}
                 J(k+1,r-1,B)=K_k\join C_{r,B}.
\end{equation}
By symmetry of the \(k+1\) vertices of the designated clique in \(J(k+1,r-1,B)\), we may assume that the first \(k\) clique branch sets contain \(r_1,\ldots,r_k\), respectively, while the \((k+1)\)-th clique vertex serves as the root of \(C_{r,B}\).

\begin{observation}\label{obs:component}
For any \(Z\subseteq V(G)\setminus P\), if \(A(Z)\) contains a model of \(J(k+1,r-1,B)\) rooted at \(R\), then some connected component of \(G[Z]\) is a witness.
\end{observation}
\begin{proof}
In~\eqref{eq:witness}, the branch sets of the connected graph \(C_{r,B}\) are disjoint from the \(k\) terminal clique branch sets and hence avoid \(R\), so their union lies in a single component \(Y\) of \(G[Z]\). Restricting each terminal clique branch set \(A_j\) (\(j\in[k]\)) to \((A_j\cap V(Y))\cup\{r_j\}\) preserves its connectivity in \(A(V(Y))\) (any shortest path in \(A(Z)[A_j]\) from a vertex in \(A_j\cap V(Y)\) to \(r_j\) stays inside \(Y\) prior to \(r_j\)) as well as all adjacencies to the \(C_{r,B}\)-branch sets and within \(R\). Thus \(V(Y)\) is a witness.
\end{proof}

\begin{lemma}\label{lem:pack}
If \(J(k,r,d)\noMinor G\), then \(G-P\) contains at most $M_k(d)=2^k(d+k-1)$
pairwise disjoint witnesses.
\end{lemma}
\begin{proof}
For any witness \(Z\), let \(A_1,\ldots,A_k\) be the clique branch sets containing \(r_1,\ldots,r_k\) and \((B_x:x\in V(C_{r,B}))\) be the branch sets of \(C_{r,B}\) in \(A(Z)\). For each leaf \(y\) of the underlying complete \(B\)-ary tree of \(C_{r,B}\) (including the unique vertex when \(r=1\)) and each \(j\in[k]\), connectivity of \(A(Z)[A_j]\) and its adjacency to \(B_y\subseteq Z\) provide a simple path \(P_{j,y}\) in \(A(Z)\) from \(r_j\) to \(B_y\) whose vertices prior to its endpoint in \(B_y\) all lie in \(A_j\). Because \(A_j\cap R=\{r_j\}\), the vertex of \(P_{j,y}\) immediately following \(r_j\) lies in \(Z\) and is adjacent to \(r_j\) in \(A(Z)\), hence has a neighbor \(s_j(y)\in R_j\) in \(G\). Color each leaf \(y\) by the tuple \(\bigl(s_1(y),\ldots,s_k(y)\bigr)\in R_1\times\cdots\times R_k\).

There are at most \(2^k\) colors, and \(B=2^k(d+1)\) with \(1\le d<d+1\). By Lemma~\ref{lem:leaf} (with \(m=r\), \(b=d+1\) and \(q=2^k\)), \(C_{r,B}\) contains a model of \(C_{r,d}\) in which every branch set contains a leaf of a single common color \((s_1,\ldots,s_k)\). Composing that model with \((B_x)\) yields a model \((D_v:v\in V(C_{r,d}))\) of \(C_{r,d}\) in \(G[Z]\) such that each \(D_v\) contains \(B_{y_v}\) for a leaf \(y_v\) of color \((s_1,\ldots,s_k)\). For each \(j\in[k]\), define
\[
        L_j=\{s_j\}\cup
        \bigcup_{v\in V(C_{r,d})}
                 \bigl(V(P_{j,y_v})\setminus(\{r_j\}\cup B_{y_v})\bigr).
\]
Replacing \(r_j\) by \(s_j\) in \(P_{j,y_v}\) produces a path in \(G\) whose segment before its last vertex (which lies in \(B_{y_v}\subseteq D_v\)) stays inside \(L_j\) and connects to \(s_j\), while its last edge joins \(L_j\) to \(D_v\) (when \(P_{j,y_v}\) has length \(1\), \(s_j\) itself is adjacent in \(G\) to \(B_{y_v}\subseteq D_v\)). Consequently, \(G[L_j]\) is connected and adjacent to \(D_v\) for every \(v\in V(C_{r,d})\). Since \(L_j\setminus\{s_j\}\subseteq A_j\setminus\{r_j\}\subseteq Z\) and \(s_j\in R_j\), the sets \(L_1,\ldots,L_k\) and \((D_v:v\in V(C_{r,d}))\) are pairwise disjoint.

Suppose for contradiction that more than \(M_k(d)=2^k(d+k-1)\) pairwise disjoint witnesses exist. By pigeonhole over the at most \(2^k\) tuples in \(R_1\times\cdots\times R_k\), at least \(d+k\) pairwise disjoint witnesses yield the same tuple \((s_1,\ldots,s_k)\); retain \(d+k\) of them. For each \(j\in[k]\), let \(L_j^*\) be the union of their \(d+k\) sets \(L_j\), which meet at \(s_j\) and are otherwise disjoint inside the respective witnesses, so \(G[L_j^*]\) is connected. For \(i\in[d+k]\), let \(Y_i\) be the union of the branch sets of the \(i\)-th retained \(C_{r,d}\)-model. Then \(L_1^*,\ldots,L_k^*,Y_1,\ldots,Y_{d+k}\) are pairwise disjoint, each \(G[Y_i]\) is connected, and every \(L_j^*\) is adjacent in \(G\) to every branch set inside each \(Y_i\). Enlarging \(L_j^*\) to \(L_j^*\cup Y_{d+j}\) for each \(j\in[k]\) produces \(k\) pairwise disjoint connected sets in \(G\) that are pairwise adjacent (via the edge between \(Y_{d+j}\) and \(L_{j'}^*\) for \(j\ne j'\)) and adjacent to every branch set of the first \(d\) models of \(C_{r,d}\), yielding a model of \(J(k,r,d)\) in \(G\), a contradiction.
\end{proof}

Our next lemma combines the bag-transversal method of Robertson and Seymour~\cite[(8.7)]{RS}, natural tree decompositions~\cite{FN}, and the tree-marking argument of~\cite[Lemmas~6--8]{Grid}. We give a proof to track the exact two-component neighborhood bound in \(L-V(Q)\).

\begin{lemma}\label{lem:hit}
Let \(t\in\N\), \(M\in\Nzero\), and let \(L\) be a graph with \(\tw(L)<t\). Suppose \(\W\) is a family of nonempty connected vertex sets of \(L\) containing no \(M+1\) pairwise disjoint members. Then there exists a set \(S\subseteq V(L)\) with \(|S|\le 2Mt\) meeting every member of \(\W\) such that, for every component \(Q\) of \(L-S\), at most two components of \(L-V(Q)\) have a neighbor in \(Q\).
\end{lemma}
\begin{proof}
We construct \(S\) independently in each connected component \(L_0\) of \(L\). Every member of \(\W\) is connected and hence lies in a unique component of \(L\); let \(\nu\) be the maximum number of pairwise disjoint members of \(\W\) contained in \(L_0\), so the sum of \(\nu\) over all components \(L_0\) of \(L\) is at most \(M\). If \(\nu=0\), no member of \(\W\) lies in \(L_0\) and we select no vertices from \(L_0\); the sole component \(Q=L_0\) of \(L_0-\varnothing\) has no neighbors in \(L-V(Q)\).

Assume now that \(\nu\ge1\). We first show that \(L_0\) admits a \emph{natural} tree decomposition \((T,(W_x))\) with nonempty bags of size at most \(t\), meaning that for every edge \(e\in E(T)\), the union of the bags on each side of \(T-e\) induces a connected subgraph of \(L_0\). Note first that in any tree decomposition of a nonempty graph, deleting all empty-bag nodes leaves a nonempty forest whose components can be reconnected by arbitrary edges into a tree without altering any vertex's occurrence set (since no vertex occurs in an empty bag, each occurrence subtree already lies within one component of that forest). Among all tree decompositions of \(L_0\) with nonempty bags of size at most \(t\), choose \((T,(W_x))\) minimizing lexicographically the tuple \((n_t,n_{t-1},\ldots,n_1)\in\Nzero^t\), where \(n_s\) is the number of bags of size \(s\). Any two adjacent bags in \(T\) must intersect, since otherwise cutting the edge between them would partition \(V(L_0)\) into two nonempty anticomplete sets, contradicting connectivity of \(L_0\). If naturalness failed, some component \(T'\) of \(T-e\) (for an edge \(e=r_0r'\in E(T)\) with \(r'\in V(T')\)) would have bag union \(U=\bigcup_{x\in V(T')}W_x\) such that \(L_0[U]\) has \(p\ge2\) connected components \(U_1,\ldots,U_p\). Replace \(T'\) by \(p\) disjoint copies \(T'_1,\ldots,T'_p\), giving the copy of \(x\in V(T')\) in \(T'_i\) the bag \(W_x\cap U_i\) and joining the copy of \(r'\) in \(T'_i\) to \(r_0\), and then remove all empty bags as above. Each vertex of \(U\) lies in a unique \(U_i\) (preserving its occurrence subtree, including across \(r_0r'\) if it also occurs outside \(T'\)), and every edge of \(L_0\) covered in \(T'\) lies in \(L_0[U]\) and hence inside a single \(U_i\), so the result is a valid tree decomposition of \(L_0\). Because \(T'\) is connected and adjacent bags in \(T'\) intersect while every \(U_i\) is nonempty, at least one bag \(W_x\) (\(x\in V(T')\)) meets two or more sets \(U_i\). Every bag in \(T'\) that meets multiple \(U_i\) splits into strictly smaller nonempty bags, whereas bags meeting only one \(U_i\) keep their size once; hence \(n_s\) strictly decreases at the largest size \(s\) of a split bag while remaining unchanged for larger sizes, contradicting lexicographic minimality.

Root the natural decomposition tree \(T\) arbitrarily. For each \(Z\in\W\) with \(Z\subseteq V(L_0)\), connectivity of \(L_0[Z]\) implies that \(T_Z=\{x\in V(T):W_x\cap Z\ne\varnothing\}\) induces a nonempty subtree of \(T\). Repeatedly select a remaining subtree \(T_Z\) whose highest node \(x\) (closest to the root) has maximum depth, mark \(x\), and discard all subtrees containing \(x\). Any remaining subtree that meets the selected \(T_Z\) has highest node no deeper than \(x\), and since both highest nodes are ancestors of a common node, \(x\) lies on that subtree and is discarded as well; thus the selected subtrees---and hence their underlying sets \(Z\in\W\)---are pairwise disjoint, producing \(r\in[1,\nu]\) initial marks. Mark in addition every node of degree at least \(3\) in the minimal subtree \(T^*\) of \(T\) spanning the initial marks. Since every leaf of \(T^*\) is an initial mark, \(T^*\) has at most \(r-2\) nodes of degree at least \(3\) when \(r\ge2\) (and \(0\) when \(r=1\)), giving at most \(2\nu-1\) marked nodes in total. Moreover, every unmarked component \(U_T\) of \(T\) after deleting the marks is adjacent in \(T\) to at most two marked nodes: the pairwise paths in \(T\) (and hence in \(T^*\)) among three marked neighbors of \(U_T\) would meet at a branch vertex of degree at least \(3\) in \(T^*\) inside \(U_T\), which would have been marked.

Let \(S\) be the union of all marked bags over all components of \(L\); then \(S\) meets every member of \(\W\) and \(|S|\le\sum (2\nu-1)t\le 2Mt\). Fix a component \(Q\) of \(L-S\) in \(L_0\) (with \(\nu\ge1\)). The set \(T_Q=\{x\in V(T):W_x\cap V(Q)\ne\varnothing\}\) induces a nonempty connected subtree of \(T\) containing no marked nodes, so \(T_Q\) lies inside a single unmarked component \(U_T\), which has at most two marked neighbors in \(T\). Every neighbor \(v\in N_L(V(Q))\) belongs to \(S\cap V(L_0)\), occurs in some bag of \(T_Q\subseteq V(U_T)\) covering its edge to \(Q\), and also occurs in some marked bag; by connectivity of \(v\)'s occurrence subtree, \(v\in W_m\) for a marked neighbor \(m\) of \(U_T\). Cutting the unique edge of \(T\) from \(m\) into \(U_T\) places \(m\) on the side disjoint from \(V(U_T)\supseteq T_Q\), so the union \(B_m\) of all bags on \(m\)'s side is disjoint from \(V(Q)\), contains \(W_m\), and induces a connected subgraph of \(L_0-V(Q)\subseteq L-V(Q)\) by naturalness. Thus each of the at most two marked neighbors \(m\) of \(U_T\) contributes neighbors of \(Q\) from at most one component of \(L-V(Q)\).
\end{proof}

\section{Partitions with prescribed parts}\label{sec:upper}
We now establish our inductive partition theorem. Imposing the treewidth hypothesis on \(G\) only \emph{after} deleting the prescribed boundary parts is what enables us to invoke~\eqref{eq:faithful} on \(F_0-R\), even though the auxiliary graph \(F\) formed by contracting disconnected boundary pairs need not be a minor of \(G\).

\begin{theorem}\label{thm:partition}
Let \(k,r,d,t\in\N\), and let \(G\) be a \(J(k,r,d)\)-minor-free graph. Suppose \(R_1,\ldots,R_\ell\subseteq V(G)\) are pairwise disjoint nonempty sets of size at most \(2\) each, where \(0\le\ell\le k\), such that
\[
                   \tw\Bigl(G-\bigcup_{j=1}^{\ell}R_j\Bigr)<t.
\]
Then \(G\) admits an \(H\)-partition of width at most \(c_{k,r}(d)t\) for some nonempty graph \(H\) with \(\tw(H)\le k+2r-2\) in which \(R_1,\ldots,R_\ell\) are exact parts indexed by distinct vertices of a clique in \(H\).
\end{theorem}

\begin{proof}
We induct lexicographically on \((r,|V(G)|)\), allowing \(k,d,t,\ell\) and the prescribed sets to vary. Put
\[
      c=c_{k,r}(d),\qquad B=2^k(d+1),\qquad D=4^k(d+3).
\]
We first record three numerical inequalities. Because \(r\ge1\), the exponent in~\eqref{eq:c} satisfies \((k+r-1)^2-k(k-1)+1\ge k+1\), so \(c\ge 2^{k+1}(d+k+4)>\max\{2,k,2M_k(d)\}\). Next, since \(3k+1\le 2^{k+1}\) for all \(k\ge1\),
\[
      b_k(B)=2^k\bigl(2^k(d+1)+3k+1\bigr)=4^k(d+1)+2^k(3k+1)\le 4^k(d+3)=D.
\]
Finally, when \(r\ge2\), replacing \((k,r)\) by \((k+1,r-1)\) leaves \(k+r-1\) unchanged and decreases the exponent in~\eqref{eq:c} by \((k+1)k-k(k-1)=2k\); since \(k+5\le 4^k(k+1)\) for all \(k\ge1\),
\begin{equation}\label{eq:cost}
 \frac{c_{k+1,r-1}(D)}{c_{k,r}(d)}
   =\frac{4^{-k}\bigl(4^k(d+3)+k+5\bigr)}{d+k+4}
   =\frac{4^k(d+3)+k+5}{4^k(d+k+4)}\le1 .
\end{equation}

If \(\bigl|V(G)\setminus\bigcup_{j=1}^{\ell}R_j\bigr|\le k\), take \(H=K_{\ell+1}\), assign \(R_1,\ldots,R_\ell\) to the first \(\ell\) vertices of \(H\) and assign all remaining vertices of \(G\) to the \((\ell+1)\)-th vertex; then \(\tw(H)=\ell\le k\le k+2r-2\) and every part has size at most \(\max\{2,k\}\le ct\). Assume henceforth that more than \(k\) vertices lie outside \(\bigcup_{j=1}^{\ell}R_j\). Choose \(k-\ell\) distinct unprescribed vertices as additional singleton sets \(R_{\ell+1},\ldots,R_k\); deleting them can only decrease treewidth, and any valid partition preserving \(R_1,\ldots,R_k\) as exact parts on a clique also preserves \(R_1,\ldots,R_\ell\). Define \(P=\bigcup_{j=1}^k R_j\), \(R=\{r_1,\ldots,r_k\}\) and \(A(Z)\) as in Section~\ref{sec:packing}, and put \(L=G-P\), so \(\tw(L)<t\).

\smallskip\noindent\emph{Step 1: Hitting the witnesses.}
By Lemmas~\ref{lem:pack} and~\ref{lem:hit} (with \(M=M_k(d)\)), there exists a set \(S\subseteq V(L)\) meeting every witness in \(L\) such that \(|S|\le 2M_k(d)t\le ct\) and
\begin{equation}\label{eq:twosides}
 \begin{gathered}
  \text{for every component \(Q\) of \(L-S\), at most two components}\\
  \text{of \(L-V(Q)\) have a neighbor in \(Q\).}
 \end{gathered}
\end{equation}
Set \(F=A(V(L)\setminus S)\). By Observation~\ref{obs:component}, any model of \(J(k+1,r-1,B)\) in \(F\) rooted at \(R\) would yield a witness in \(L-S\), impossible since \(S\) meets every witness. Hence \(F\) contains no model of \(J(k+1,r-1,B)\) rooted at \(R\), and \(F-R=L-S\).

\smallskip\noindent\emph{Step 2: Constructing the central partition.}
We find a set \(C\subseteq V(F)\) with \(R\subseteq C\) and an \(H_0\)-partition \(\pi_0\) of \(F_0=\Tor_F(C)\) such that, writing \(N_i=N_F(W_i)\) for each component \(W_i\) of \(F-C\):
\begin{enumerate}
\item \(|N_i|<k\) for every component \(W_i\) of \(F-C\);
\item \(\pi_0\) has width at most \(ct\), and \(\{r_1\},\ldots,\{r_k\}\) are exact parts of \(\pi_0\) (so \(\pi_0(r_1),\ldots,\pi_0(r_k)\) are distinct and form a clique in \(H_0\), as \(R\) is a clique in \(F_0\));
\item \(\tw(H_0)\le k+2r-3\).
\end{enumerate}
When \(r=1\), the excluded \(R\)-rooted model in \(F\) is \(J(k+1,0,B)=K_{k+1}\). Take \(C=R\). No component \(W_i\) of \(F-R\) can be adjacent in \(F\) to all \(k\) vertices of \(R\), as \(V(W_i)\) together with the singletons \(\{r_1\},\ldots,\{r_k\}\) would form an \(R\)-rooted model of \(K_{k+1}\); thus~(i) holds. Moreover \(F_0=\Tor_F(R)=K_k\), so the bijection \(\pi_0\) onto \(H_0=K_k\) has width \(1\le ct\) and \(\tw(H_0)=k-1=k+2r-3\), satisfying~(ii) and~(iii).

When \(r\ge2\), apply Lemma~\ref{lem:core} to \(F\) with \(m=r-1\ge1\), \(B\) in place of \(d\), and \(D\ge b_k(B)\). This yields \(C\supseteq R\) satisfying~(i), a faithful model of \(F_0=\Tor_F(C)\) in \(F\), and \(J(k+1,r-1,D)\noMinor F_0\). By~\eqref{eq:faithful},
\[
        F_0-R\minor F-R=L-S,\qquad\text{whence}\qquad \tw(F_0-R)\le\tw(L)<t .
\]
Since \(r-1<r\), the induction hypothesis applies to \(F_0\) with parameters \((k+1,r-1,D,t)\) and the \(k\le k+1\) prescribed singletons \(\{r_1\},\ldots,\{r_k\}\), yielding an \(H_0\)-partition \(\pi_0\) of \(F_0\) of width at most \(c_{k+1,r-1}(D)t\le ct\) (by~\eqref{eq:cost}) with \(\tw(H_0)\le (k+1)+2(r-1)-2=k+2r-3\), establishing~(ii) and~(iii).

In both cases, every \(N_i\) is a clique in \(F_0\), so \(\pi_0(N_i)\) is a clique in \(H_0\). Form \(H_*\) from \(H_0\) by adding a new universal vertex \(z\), so \(\tw(H_*)\le k+2r-2\). Define an \(H_*\)-partition of \(G\bigl[P\mathbin{\dot\cup}S\mathbin{\dot\cup}(C\setminus R)\bigr]\) by replacing \(\{r_j\}\) with \(R_j\) at index \(\pi_0(r_j)\) for each \(j\in[k]\), keeping \(\pi_0\) on \(C\setminus R\), and assigning \(S\) (possibly empty) to \(z\). Every part has size at most \(\max\{2,|S|,ct\}\le ct\), and all induced edges are respected: edges within or between the sets \(R_j\) because \(R\) is a clique in \(F_0\), edges between \(R_j\) and \(C\setminus R\) by definition of \(F\), edges inside \(C\setminus R\) because \(G[C\setminus R]\subseteq F_0\), and edges meeting \(S\) by universality of \(z\).

\smallskip\noindent\emph{Step 3: Recursing on the remaining components and gluing.}
Fix a component \(W_i\) of \(F-C\). Since \(F-C=(L-S)-(C\setminus R)\), the connected set \(V(W_i)\) lies in a unique component \(Q_i\) of \(L-S\), and every neighbor of \(W_i\) in \(N_i\setminus R\subseteq C\setminus R\) also lies in \(Q_i\). By~\eqref{eq:twosides}, \(L-V(Q_i)\) has \(q\le2\) components \(Y_1,\ldots,Y_q\) adjacent in \(L\) to \(Q_i\). Note that \(Y_1,\ldots,Y_q\subseteq V(L)\setminus V(Q_i)\) are disjoint from \(P\) and from \(V(Q_i)\supseteq V(W_i)\cup(N_i\setminus R)\). Starting from \(G\), contract each \(Y_a\) (\(a\in[q]\)) into a single vertex \(y_a\), put \(Z_i=\{y_1,\ldots,y_q\}\), define the boundary family
\[
 \mathcal B_i=
 \{R_j:r_j\in N_i\}\ \cup\
 \{\{u\}:u\in N_i\setminus R\}\ \cup\
 \bigl(\{Z_i\}\setminus\{\varnothing\}\bigr),
\]
and delete all vertices outside \(V(W_i)\cup\bigcup_{U\in\mathcal B_i}U\) to obtain a minor \(G_i\minor G\).

The sets in \(\mathcal B_i\) are pairwise disjoint nonempty subsets of \(V(G_i)\setminus V(W_i)\) of size \(1\) or \(2\), and \(|\mathcal B_i|\le |N_i|+1\le k\) by~(i). Moreover, since \(|N_i|<k=|R|\), at least one \(r_{j_0}\in R\) is absent from \(N_i\); its entire nonempty set \(R_{j_0}\) is deleted in forming \(G_i\), while contracting \(Y_1,\ldots,Y_q\) does not increase vertex count, so \(|V(G_i)|<|V(G)|\). Because \(G_i\minor G\), we have \(J(k,r,d)\noMinor G_i\), and \(G_i-\bigcup_{U\in\mathcal B_i}U=G[V(W_i)]\subseteq L\) has treewidth less than \(t\). By induction at the same value of \(r\), \(G_i\) admits an \(H_i\)-partition \(\pi_i\) of width at most \(ct\) with \(\tw(H_i)\le k+2r-2\) in which the members of \(\mathcal B_i\) are exact parts indexed by distinct vertices of a clique \(D_i\subseteq V(H_i)\).

Take pairwise disjoint copies of \(H_*\) and the hosts \(H_i\). For each \(i\), define \(\varphi_i\colon D_i\to V(H_*)\) by mapping the index of each boundary part in \(\mathcal B_i\) according to
\[
 \begin{array}{cc}
    \toprule
   \text{boundary part in }\mathcal B_i&\text{image in }V(H_*)\\ \midrule
    R_j\ (r_j\in N_i)&\pi_0(r_j)\\
    \{u\}\ (u\in N_i\setminus R)&\pi_0(u)\\
    Z_i\ (q>0)&z\\ \bottomrule
 \end{array}
\]
Since \(\varphi_i(D_i)\subseteq\pi_0(N_i)\cup\{z\}\) is a clique in \(H_*\), iteratively applying Lemma~\ref{lem:glue} to glue each \(H_i\) onto \(H_*\) along \(\varphi_i\) produces a host \(H\) with \(\tw(H)\le k+2r-2\) without identifying any two vertices of \(H_*\). Because the members of \(\mathcal B_i\) are exact parts of \(\pi_i\), the parts of \(\pi_i\) indexed by \(V(H_i)\setminus D_i\) partition \(V(W_i)\). Retaining the central \(H_*\)-partition on \(P\mathbin{\dot\cup}S\mathbin{\dot\cup}(C\setminus R)\) together with the parts on \(V(H_i)\setminus D_i\) for every \(W_i\) partitions \(V(G)\) into parts of size at most \(ct\) (excluding all contracted vertices \(y_a\)), keeping \(R_1,\ldots,R_k\) as exact parts on distinct vertices of a clique in \(H\).

Finally, consider any edge \(wv\in E(G)\) with \(w\in V(W_i)\). Since the components \(W_i\) of \(F-C\) have no edges of \(G\) between distinct components, either \(v\in V(W_i)\), \(v\in R_j\) with \(r_j\in N_i\), \(v\in N_i\setminus R\), or \(v\in S\). The first three cases are edges of \(G_i\) whose boundary endpoints map via \(\varphi_i\) to \(\pi_0(r_j)\) or \(\pi_0(u)\). In the last case, \(v\in S\subseteq V(L)\setminus V(Q_i)\) is adjacent in \(L\) to \(w\in V(W_i)\subseteq V(Q_i)\), so \(v\in V(Y_a)\) for some \(a\in[q]\); thus \(wy_a\in E(G_i)\), and \(\varphi_i\) maps the index of \(Z_i\) to \(z\), the part of \(S\). Every edge of \(G\) is therefore respected, completing the induction.
\end{proof}

\begin{proof}[Proof of the upper bound in Theorem~\ref{thm:joins}]
Apply Theorem~\ref{thm:partition} with \(\ell=0\) and invoke~\eqref{eq:partition}.
\end{proof}

\section{Matching lower bounds}\label{sec:lower}
Iterating universal apex vertices forces only one new clique vertex per step in any bounded-width partition, yielding the lower bound \(h-2\) of~\cite[Section~3]{Grid}. To force two clique vertices per step, we replace the single apex by an outer path and attach copies along every edge of that path.

\begin{figure}[!htbp]
\centering
\begin{tikzpicture}[x=1cm,y=1cm,line cap=round]
\draw[thick] (0,0)--(5.4,0);
\foreach \x in {0,.9,4.5,5.4}{\fill (\x,0) circle (1.9pt);}
\foreach \x in {1.25,2.7,4.15}{
 \draw[leafink,semithick] (.9,0)--(\x,1.47)--(4.5,0);
 \draw[leafink,fill=white,rounded corners=2pt] (\x-.56,1.12) rectangle (\x+.56,1.8);
 \node at (\x,1.46) {\small \(T\)};
}
\node[below] at (.9,0) {\(u\)};
\node[below] at (4.5,0) {\(v\)};
\node at (2.7,-.88) {\small (a) Copies on one edge};
\begin{scope}[xshift=6.9cm]
\draw[thick] (0,.62)--(5.4,.62);
\draw[very thick,leafink] (1.8,.62)--(3.6,.62);
\foreach \x in {0,1.8,2.7,3.6,5.4}{\fill (\x,.62) circle (2pt);}
\foreach \x in {.9,4.5}{
 \draw[fill=white,thick] (\x,.62) circle (3pt);
 \node[below] at (\x,.44) {\(S\)};
}
\draw[leafink,dashed,rounded corners=4pt] (1.47,.24) rectangle (3.93,1.05);
\node[above,leafink] at (2.7,1.09) {\(A\cap V(P)\)};
\node at (2.7,-.88) {\small (b) The two boundary vertices};
\end{scope}
\end{tikzpicture}
\caption{In (a), \(T=T_{h-1,n}\), and each segment to a box represents complete adjacency to that copy (three copies on \(uv\) shown). In (b), the open circles form the boundary set \(S\) of Lemma~\ref{lem:interval}.}
\label{fig:path}
\end{figure}
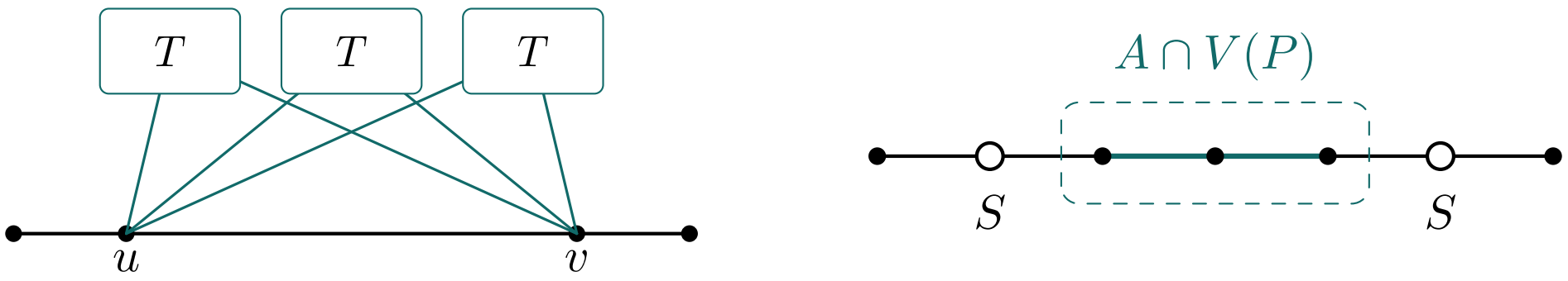

For \(n\ge2\), let \(T_{2,n}=P_n\) be the \(n\)-vertex path. Inductively, for \(h\ge3\), start with an \emph{outer path} \(P=P_n\) and, for each edge \(uv\in E(P)\), attach \(n\) pairwise disjoint fresh copies of \(T_{h-1,n}\) by joining both \(u\) and \(v\) to every vertex of each of those \(n\) copies, adding no other edges; call the resulting graph \(T_{h,n}\) and call \(uv\) the \emph{supporting edge} of each copy attached to it, as illustrated in Figure~\ref{fig:path}(a).

\begin{lemma}\label{lem:interval}
Let \(h\ge3\), \(n\ge2\), and let \(A\subseteq V(T_{h,n})\) be nonempty and connected in \(T_{h,n}\). There exists a set \(S\subseteq V(T_{h,n})\setminus A\) with \(|S|\le2\) such that every component of \(T_{h,n}-(A\cup S)\) adjacent to \(A\) is contained in a single attached copy of \(T_{h-1,n}\).
\end{lemma}
\begin{proof}
Let \(P\) be the outer path of \(T_{h,n}\). If \(A\cap V(P)=\varnothing\), connectivity places \(A\) inside a single attached copy \(T^*\); taking \(S=\{u,v\}\) to be the endpoints of the supporting edge of \(T^*\) isolates \(V(T^*)\setminus A\) from the rest of \(T_{h,n}-(A\cup S)\), so every neighbor of \(A\) outside \(A\cup S\) and its component in \(T_{h,n}-(A\cup S)\) lie in \(T^*\).

Suppose instead that \(I=A\cap V(P)\) is nonempty. Because every attached copy has outside neighbors only on a single edge of \(P\), deleting any internal vertex of \(P\) separates its predecessors on \(P\) from its successors in \(T_{h,n}\); connectivity of \(A\) therefore forces \(I\) to be a contiguous interval of \(P\). Let \(S\subseteq V(P)\setminus I\) consist of the immediate predecessor and immediate successor of \(I\) on \(P\) whenever they exist, so \(|S|\le2\); see Figure~\ref{fig:path}(b). Any attached copy that meets \(A\) or is adjacent to \(A\) must have at least one endpoint of its supporting edge in \(I\) (by connectivity of \(A\) and the absence of edges between distinct copies), and hence has \emph{both} endpoints of its supporting edge in \(I\cup S\subseteq A\cup S\). Likewise, no vertex of \(V(P)\setminus(I\cup S)\) is adjacent to \(A\). Consequently, every vertex of \(T_{h,n}-(A\cup S)\) adjacent to \(A\) lies in an attached copy whose supporting endpoints both belong to \(A\cup S\), so its entire component in \(T_{h,n}-(A\cup S)\) remains inside that copy.
\end{proof}

\begin{lemma}\label{lem:lower}
For all integers \(h,n\ge2\), the graph \(T_{h,n}\) has the following properties:
\begin{enumerate}
\item \(\tw(T_{h,n})=2h-3\), and \(T_{h,n}\) contains \(K_{2h-2}\);
\item \(C_{h,3}\noMinor T_{h,n}\);
\item for every \(c\in\N\) with \(n>2c\) and every \(H\)-partition \(\pi\) of \(T_{h,n}\) of width at most \(c\), the image \(\pi(V(T_{h,n}))\) contains a clique of order \(2h-2\) in \(H\).
\end{enumerate}
\end{lemma}
\begin{proof}
We induct on \(h\ge2\). When \(h=2\), \(T_{2,n}=P_n\) (\(n\ge2\)) has treewidth \(1\), contains \(K_2\), and excludes \(C_{2,3}=K_{1,3}\) since every minor of a path has maximum degree at most \(2\); if \(n>2c>c\), then \(P_n\) cannot lie in a single part of \(\pi\), so some edge of \(P_n\) has endpoints in distinct parts, giving a \(K_2\) in \(H\) on \(\pi(V(P_n))\).

Now let \(h\ge3\). For~(i), a \(K_{2h-4}\) inside an attached copy together with both endpoints of its supporting edge forms \(K_{2h-2}\), giving \(\tw(T_{h,n})\ge 2h-3\). Conversely, start from the path decomposition of \(P\) whose bags are the edges of \(P\) in order; for each attached copy, add both endpoints of its supporting edge \(uv\) to every bag of an optimal tree decomposition of that copy (raising its bag sizes to at most \((2h-4)+2=2h-2\)) and join one node of that decomposition to the bag \(\{u,v\}\). Every edge is covered and occurrence subtrees remain connected, so \(\tw(T_{h,n})\le 2h-3\).

For~(ii), suppose \(T_{h,n}\) contained a model of \(C_{h,3}=K_1\join (3C_{h-1,3})\), and let \(A\) be the branch set of the universal root. The unions \(U_1,U_2,U_3\) of the branch sets of the three copies of \(C_{h-1,3}\) are connected, pairwise disjoint, disjoint from \(A\), and each adjacent to \(A\). Let \(S\subseteq V(T_{h,n})\setminus A\) with \(|S|\le2\) be given by Lemma~\ref{lem:interval}. At least one \(U_j\) avoids \(S\), so \(U_j\) lies in a component of \(T_{h,n}-(A\cup S)\) adjacent to \(A\), which Lemma~\ref{lem:interval} places inside a single attached copy of \(T_{h-1,n}\), contradicting \(C_{h-1,3}\noMinor T_{h-1,n}\).

For~(iii), since \(|V(P)|=n>c\), some edge \(uv\in E(P)\) has \(\pi(u)\ne\pi(v)\), so \(\pi(u)\pi(v)\in E(H)\). At most \(2c\) vertices of \(T_{h,n}\) belong to \(\pi^{-1}(\{\pi(u),\pi(v)\})\). Because \(n>2c\) pairwise disjoint copies of \(T_{h-1,n}\) are attached to \(uv\), at least one copy \(T^*\) avoids \(\pi^{-1}(\{\pi(u),\pi(v)\})\). By induction on \(T^*\), \(\pi(V(T^*))\) contains a clique of order \(2h-4\) in \(H\); since every vertex of \(T^*\) is adjacent to both \(u\) and \(v\) and has image outside \(\{\pi(u),\pi(v)\}\), adjoining \(\pi(u)\) and \(\pi(v)\) yields a clique of order \(2h-2\) in \(H\) within \(\pi(V(T_{h,n}))\).
\end{proof}

For \(m,n\ge2\), define recursively
\[
   G_0(m,n)=T_{m,n},\qquad
   G_i(m,n)=K_1\join\bigl(nG_{i-1}(m,n)\bigr)\quad(i\in\N),
\]
calling the added universal vertex at step \(i\ge1\) the \emph{apex} of \(G_i(m,n)\).

\begin{lemma}\label{lem:iter}
Let \(m,n\ge2\) and \(i\in\Nzero\). The graph \(G_i=G_i(m,n)\) has treewidth \(2m-3+i\), contains \(K_{2m-2+i}\), and satisfies \(K_i\join C_{m,3}\noMinor G_i\). Moreover, for every \(c\in\N\) with \(n>2c\) and every \(H\)-partition \(\pi\) of \(G_i\) of width at most \(c\), \(\pi(V(G_i))\) contains a clique of order \(2m-2+i\) in \(H\).
\end{lemma}
\begin{proof}
The base case \(i=0\) is Lemma~\ref{lem:lower}. Let \(i\ge1\). Inductively, adjoining the apex to a \(K_{2m-3+i}\) in one copy of \(G_{i-1}\) gives \(K_{2m-2+i}\), while connecting optimal tree decompositions of the \(n\) copies into a tree and adding the apex to every bag shows \(\tw(G_i)=2m-3+i\).

If \(G_i\) contained a model of \(K_i\join C_{m,3}\), deleting the apex of \(G_i\) and discarding whichever single branch set contained it (if any) leaves a model in \(nG_{i-1}\) of a supergraph of \(K_{i-1}\join C_{m,3}\)---immediate if a vertex of \(K_i\) or nothing was lost, and obtained by substituting one universal vertex of \(K_i\) if a vertex of \(C_{m,3}\) was lost. Because \(K_{i-1}\join C_{m,3}\) is connected, that model lies in one copy of \(G_{i-1}\), contradicting the induction hypothesis.

Finally, given an \(H\)-partition \(\pi\) of \(G_i\) of width at most \(c\) with \(n>2c\), the part containing the apex meets at most \(c-1<n\) copies of \(G_{i-1}\). Choosing a copy disjoint from that part gives a clique of order \(2m-3+i\) in \(\pi(V(G_i))\) avoiding the apex's index and completely adjacent to it in \(H\), yielding a clique of order \(2m-2+i\).
\end{proof}

\begin{proof}[Completion of the proof of Theorem~\ref{thm:joins}]
Fix \(k,r\in\N\) and \(d\ge3\), and put \(w=k+2r-2\ge1\). Let \(f\colon\Nzero\to\N\) be any proposed binding function. Choose an integer \(n>2f(w)\ge2\) and set \(G=G_{k-1}(r+1,n)\). Since \(r+1\ge2\), Lemma~\ref{lem:iter} gives
\[
            \tw(G)=2(r+1)-3+(k-1)=w\qquad\text{and}\qquad
            K_{k-1}\join C_{r+1,3}\noMinor G .
\]
As \(d\ge3\), we have \(K_{k-1}\join C_{r+1,3}\subseteq K_{k-1}\join C_{r+1,d}=J(k,r,d)\) by~\eqref{eq:join}, so \(G\in\G_{J(k,r,d)}\). For any nonempty graph \(H\) with \(G\subseteq H\boxtimes K_{f(\tw(G))}\), equivalence~\eqref{eq:partition} gives an \(H\)-partition of \(G\) of width at most \(f(w)\), so Lemma~\ref{lem:iter} forces \(K_{w+1}\subseteq H\) and hence \(\tw(H)\ge w\). Combining this lower bound with Section~\ref{sec:upper} completes the proof of Theorem~\ref{thm:joins}, and therefore also of Theorem~\ref{thm:main}.
\end{proof}

\section{Two consequences}\label{sec:consequences}
When \(X\) is planar, the clique factor in Theorem~\ref{thm:main} can be bounded solely in terms of \(X\).

\begin{corollary}\label{cor:planar}
Let \(X\) be a connected planar graph of treedepth \(h\ge2\). There exists \(b_X\in\N\) such that every \(G\in\G_X\) satisfies
$G\subseteq H\boxtimes K_{b_X}$ for some graph $H$ with $\tw(H)\le 2h-3.$
\end{corollary}

\begin{proof}
By the Grid-Minor Theorem of Robertson and Seymour~\cite{RS}, there exists \(t_X\in\N\) such that \(\tw(G)<t_X\) for every \(G\in\G_X\). Apply Theorem~\ref{thm:main} with \(b_X=c_Xt_X\).
\end{proof}

Our second consequence uses Theorem~\ref{thm:joins} for larger \(k\). For \(s,d\in\N\), let \(S_{s,d}\) be the \(1\)-subdivision of \(K_{s,d}\), obtained by subdividing every edge of \(K_{s,d}\) once. For fixed \(s\), the connected graphs \(S_{s,d}\) have treedepth at most \(s+2\) (placing the \(s\)-side on a chain above the \(d\) remaining stars \(K_{1,s}\)) while having vertex cover number at least \(d\) (via a matching of size \(d\) between the \(d\)-side and distinct subdivision vertices); see~\cite[Section~1]{Grid}. Whereas Theorem~\ref{thm:main} alone would give \(\utw(\G_{S_{s,d}})\le 2(s+2)-3=2s+1\), Theorem~\ref{thm:joins} pins \(\utw(\G_{S_{s,d}})\) down to within \(1\).

\begin{proposition}\label{prop:subdivision}
For all integers \(s\ge3\) and \(d\ge s+1\), $$s+1\le \utw(\G_{S_{s,d}})\le s+2,$$
and the upper bound holds with a linear treewidth binding function.
\end{proposition}
\begin{proof}
Deleting the \(s\)-side of \(S_{s,d}\) leaves \(d\) disjoint stars \(K_{1,s}\), each centered at a vertex of the \(d\)-side. Since \(s<d\), we have \(K_{1,s}\subseteq K_{1,d}=C_{2,d}\), whence \(S_{s,d}\subseteq K_s\join(dC_{2,d})=J(s,2,d)\). Theorem~\ref{thm:joins} yields \(\utw(\G_{S_{s,d}})\le s+2(2)-2=s+2\) with a linear binding function.

For the lower bound, we verify that \(S_{s,d}\noMinor G_s(2,n)\) for every \(n\ge2\). Call each of the \(d\) stars \(K_{1,s}\) outside the \(s\)-side a \emph{star block} of \(S_{s,d}\). Given a purported model of \(S_{s,d}\) in \(G_s(2,n)\), delete the apex of \(G_s(2,n)\): if the apex belonged to the branch set of a vertex on the \(s\)-side, discard that single vertex; if it belonged to a branch set inside a star block, discard that entire star block; otherwise discard nothing. After \(j<s\) iterative apex deletions, at least \(s-j\ge1\) vertices of the \(s\)-side and at least \(d-j\ge2\) complete star blocks survive, and because every surviving star block is connected and adjacent to every surviving vertex of the \(s\)-side, the surviving subgraph of \(S_{s,d}\) is connected and its model must lie inside a single copy of \(G_{s-j}(2,n)\). Performing the \(s\)-th apex deletion inside \(G_1(2,n)=K_1\join(nP_n)\) leaves at least \(d-s\ge1\) intact star block \(K_{1,s}\) modeled in the disjoint union of paths \(nP_n\), impossible for \(s\ge3\). For any binding function \(f\colon\Nzero\to\N\), choosing \(n>2f(s+1)\) and applying Lemma~\ref{lem:iter} to \(G_s(2,n)\) (which has treewidth \(s+1\)) forces \(K_{s+2}\subseteq H\) whenever \(G_s(2,n)\subseteq H\boxtimes K_{f(s+1)}\), proving \(\utw(\G_{S_{s,d}})\ge s+1\).
\end{proof}

\section*{Use of generative AI}
AI tools were used to assist in discussing proof strategies, checking proofs, and polishing the exposition of this paper. The authors have carefully reviewed all outputs from these tools and take full responsibility for the mathematical content of the manuscript.

\phantomsection

\end{document}